\documentclass[11pt,a4paper,reqno]{amsart}
\usepackage[T1]{fontenc}
\usepackage{lmodern,amssymb}
\usepackage[expansion=false]{microtype}
\usepackage[margin=1in]{geometry}
\usepackage{indentfirst,aliascnt}
\usepackage[hidelinks]{hyperref}
\hypersetup{pdftitle={The Noether inequality for surfaces with maximal Albanese dimension},
	pdfauthor={Jiabin Du, Songbo Ling, Xin L\"u}}
\newtheorem{theorem}{Theorem}[section]
\newcommand{\sharedtheorem}[2]{%
	\newaliascnt{#1}{theorem}\newtheorem{#1}[#1]{#2}%
	\aliascntresetthe{#1}\expandafter\def\csname #1autorefname\endcsname{#2}}
\sharedtheorem{lemma}{Lemma}
\sharedtheorem{proposition}{Proposition}
\sharedtheorem{corollary}{Corollary}

\AtBeginDocument{%
	\setlength{\abovedisplayskip}{7pt plus 2pt minus 3pt}%
	\setlength{\belowdisplayskip}{7pt plus 2pt minus 3pt}}
\numberwithin{equation}{section}
\newcommand{\CC}{\mathbb C}
\newcommand{\QQ}{\mathbb Q}
\newcommand{\cO}{\mathcal O}
\newcommand{\cF}{\mathcal F}
\newcommand{\cG}{\mathcal G}
\DeclareMathOperator{\Alb}{Alb}
\DeclareMathOperator{\Gr}{Gr}
\DeclareMathOperator{\vol}{vol}
\DeclareMathOperator{\ch}{ch}
\DeclareMathOperator{\rk}{rk}
\DeclareMathOperator{\mult}{mult}
\DeclareMathOperator{\Pic}{Pic}
\newcommand{\Step}[1]{\par\smallskip\noindent\textit{#1.}\enspace}
\begin{document}
	
	\title{The Noether inequality for surfaces with maximal Albanese dimension}
	\author{Jiabin Du}
	\address{Chern Institute of Mathematics and LPMC, Nankai University, Tianjin 300071, China}
	\email{jiabin.du@nankai.edu.cn}
	\author{Songbo Ling}
	\address{School of Mathematics, Shandong University, Jinan 250100, China}
	\email{lingsongbo@sdu.edu.cn}
	\author{Xin L\"u}
	\address{School of Mathematical Sciences, Key Laboratory of MEA (Ministry of Education) \& Shanghai Key Laboratory of PMMP, East China Normal University, Shanghai 200241, China}
	\email{xlv@math.ecnu.edu.cn}
	\date{December 28, 2026}
	\thanks{This work is supported by the National Natural Science Foundation of China
		(Nos.~12601081, 12501056, W2441003 and 12331001), Nankai Zhide Foundation,
		Scientific Research Innovation Capability Support Project for Young Faculty
		(No.~SRICSPYF-ZY2025161), Shanghai Pilot Program for Basic Research
		(No.~TQ20240202), and Science and Technology Commission of Shanghai
		Municipality (No.~22DZ2229014).}
	
	\begin{abstract}
		Let $S$ be a minimal surface  of general type with maximal Albanese dimension.  We prove the sharp Noether inequality
		\begin{equation*}
			K_S^2\ge 4p_g(S)-8.
		\end{equation*}
		More precisely,  we show that $K_S^2\ge 4p_g(S)-4$ unless $S$ is the product of a curve of genus two and one of genus at least two, or the symmetric square of a curve of genus three. In the first case $K_S^2=4p_g(S)-8$, and in the second $K_S^2=4p_g(S)-6$. This proves two conjectures posed by Manetti.
		
		As a consequence, we also determine the minimum of canonical volume among all minimal surfaces of general type and of maximal Albanese dimension with prescribed geometric genus and irregularity. This answers a question of Debarre. 
		
		
	\end{abstract}
	\maketitle
	
	\section{Introduction}\label{sec:intro}
	The main purpose of this paper is to establish the sharp Noether inequality for surfaces of
	maximal Albanese dimension.
	Let $S$ be a smooth minimal projective surface of general type over $\CC$,
	and let $K_S$ be a canonical divisor on $S$. Recall that $p_g(S)=h^0(S,K_S),q(S)=h^0(S,\Omega_S^1)$ and $
	\chi(\cO_S)=1-q(S)+p_g(S)$. The classical Noether inequality \cite{Noether} states that 
	$$K_S^2\ge2p_g(S)-4.$$
	Horikawa \cite{Horikawa} classified the surfaces on the Noether line $K_S^2=2p_g(S)-4$.
	For irregular surfaces, Bombieri \cite[Lemma~14]{Bombieri} applied
	the Noether inequality to cyclic \'etale covers of arbitrarily large degree
	and obtained $K_S^2\ge2\chi(\cO_S)$. For $q(S)=1$ this gives $K_S^2\ge2p_g(S)$.
	In his fundamental work on surfaces of general type, Debarre
	\cite[Th\'eor\`emes~6.1 and~6.3]{Debarre} proved that
	\[
	K_S^2\ge2p_g(S)\quad\text{if }q(S)>0,\qquad
	K_S^2\ge2p_g(S)+2(q(S)-4).
	\]
	For Xiao's argument when $|K_S|$ is composed with a pencil, see
	\cite{DebarreAdd}. Ciliberto, Mendes Lopes and Pardini
	\cite[Theorem~1.1]{CMLP} completed the classification of irregular
	surfaces with $K_S^2=2p_g(S)$.
	Let $a\colon S\to\Alb(S)$ be the Albanese map. If $\dim a(S)=2$,
	the Severi inequality reads
	\begin{equation}\label{eq:Severi}
		K_S^2\ge 4\chi(\cO_S)=4p_g(S)-4(q(S)-1).
	\end{equation}
	Xiao \cite{Xiao} proved \eqref{eq:Severi} for surfaces fibered over
	a curve of positive genus, Konno \cite{Konno} for $K_S$ divisible by
	two in $\Pic(S)$, and Manetti \cite{Manetti} for $K_S$ ample.
	Pardini's elegant proof of the general case \cite{Pardini} combines
	Albanese liftings with the slope inequality of Xiao. Barja, Pardini and
	Stoppino \cite{BPS} and, independently, Lu and Zuo \cite{LZ}
	characterized the equality case. If $K_S^2=4\chi(\cO_S)$, then $q(S)=2$
	and the canonical model of $S$ is a double cover of $\Alb(S)$.
	
	For $q(S)=2$,  one has  $K_S^2\ge4p_g(S)-4$ by \eqref{eq:Severi}. Adding twice
	the second inequality of Debarre to \eqref{eq:Severi} eliminates $q(S)$
	and gives $K_S^2\ge\frac83p_g(S)-4$. Can we retain the coefficient
	four in a bound independent of $q(S)$?
	
    It is clear that the product $S$ of a curve
	of genus two and a curve of genus at least two satisfies $p_g(S)=2(q(S)-2) $ and $K_S^2=8(q(S)-3)=4p_g(S)-8$.
	Thus no linear lower bound can have slope greater than four. For slope
	four, the largest possible constant term is indeed $-8$.
	\begin{theorem}\label{thm:main}
		Let $S$ be a smooth minimal projective surface of general type with
		maximal Albanese dimension. Then
		\begin{equation}\label{eq:noether}
			K_S^2\ge 4p_g(S)-8.
		\end{equation}
		Moreover, $K_S^2\ge 4p_g(S)-4$ unless one of the following two cases occurs.
		\begin{itemize}
			\item[\rm (i)] $S\simeq C_1\times C_2$, where $g(C_1)=2$ and
			$g(C_2)=q(S)-2\ge2$. In this case $K_S^2=4p_g(S)-8$.
			\item[\rm (ii)] $S\simeq C^{(2)}$, where $C$ is a smooth curve of genus
			three, and $C^{(2)}$ stands for the second symmetric product of $C$, i.e., $C^{(2)}=C\times C /\sigma$ with $\sigma$ exchanging the two factors. In this case $q(S)=p_g(S)=3$ and $K_S^2=4p_g(S)-6$.
		\end{itemize}
		If $q(S)\ge4$, $K_S^2=4p_g(S)-4$ and $S$ admits no irrational pencil of
		genus at least two, then $q(S)=4$, $p_g(S)=5$, $K_S^2=16$ and the Albanese
		map of $S$ is birational onto its image.
	\end{theorem}
	
	An irrational pencil is a fibration with connected fibers over a smooth
	curve of positive genus. Its genus is that of the base.
	By Beauville's theorem \cite[Appendix, p.~345]{Debarre}, the equality
	cases of \eqref{eq:noether} and of the inequality $p_g(S)\ge2q(S)-4$ coincide.
	The last assertion of \autoref{thm:main} is sharp. A general Schoen surface \cite{Schoen}
	has $q(S)=4$, $p_g(S)=5$, $K_S^2=16$
	and admits no irrational pencil of genus at least two
	(cf.\ \cite[pp.~64--66]{CMLR}).
	
	In 1982, Debarre \cite[pp.~340--342]{Debarre} asked how small $K_S^2$
	can be when both $p_g(S)$ and $q(S)$ are fixed. He proved that
	\[
	K_S^2\ge2p_g(S)+4(q(S)-1)\qquad\text{if }p_g(S)\ge7(q(S)-1)
	\]
	and gave examples of double covers of ruled surfaces.
	Combine
	\autoref{thm:main} with Xiao's slope inequality,
	we can give an answer to Debarre's question in the following.
	
	\begin{corollary}\label{cor:pairs}
		For each Albanese dimension, the table lists all possible pairs
		$(p_g(S),q(S))$ and the corresponding minima of $K_S^2$. We require $p_g(S)\ge q(S)$ in every row.
		\[
		\renewcommand{\arraystretch}{1.14}
		\begin{array}{clc}
			\dim a(S)&\text{Range}&\min K_S^2\\ \hline
			0&q(S)=0&\max\{1,2p_g(S)-4\}\\
			1&q(S)\ge1,\quad p_g(S)\ge2q(S)-2&\quad 2p_g(S)+4(q(S)-1)\\
			2&q(S)\ge4,\quad p_g(S)=2q(S)-4&4p_g(S)-8\\
			2&q(S)=3, \quad p_g(S)=3&6\\
			2&q(S)\ge2,\quad p_g(S)\ge2q(S)-3,\quad (p_g(S),q(S))\ne(3,3)\quad &4p_g(S)-4
		\end{array}
		\]
		For $q(S)\ge2$, the minimum is attained only in Albanese dimension two
		if $p_g(S)<2q(S)$, only in dimension one if $p_g(S)>2q(S)$, and in both
		if $p_g(S)=2q(S)$.
	\end{corollary}
	
	\begin{corollary}\label{cor:min}
		Among the surfaces in \autoref{thm:main} with fixed $p_g(S)\ge2$,
		the minimum of $K_S^2$ is
		\[
		\begin{cases}
			4p_g(S)-8,&\text{if $p_g(S)\ge4$ is even,}\\
			6,&\text{if $p_g(S)=3$,}\\
			4p_g(S)-4,&\text{if $p_g(S)=2$ or $p_g(S)\ge5$ is odd.}
		\end{cases}
		\]
	\end{corollary}
	\begin{proof}
		The third row of \autoref{cor:pairs} applies precisely when $p_g(S)$ is
		even and at least four. The fourth gives the minimum for $p_g(S)=3$.
		Otherwise take $q(S)=2$ in the last row.
	\end{proof}
	
	For $p_g(S)=2,3,4$, the surfaces attaining the minimum are classified in
	\cite[Theorem~1.1(i)--(iii)]{CMLP}.
	
	\autoref{thm:main} also settles two conjectures of Manetti
	\cite[Examples~7.1--7.3, Conjectures~7.4--7.5]{Manetti}.
	\begin{corollary}\label{cor:manetti}
		Let $S$ be as in \autoref{thm:main}.
		\begin{itemize}
			\item[\rm (i)] If $q(S)=3$, then $K_S^2\ge4p_g(S)-6=4\chi(\cO_S)+2$.
			This bound is attained precisely when $S$ is the symmetric square of a smooth curve of genus three.
			\item[\rm (ii)] If $q(S)\ge4$, then $K_S^2\ge4p_g(S)-8$.
			This bound is attained precisely when $S$ is the product of two smooth curves of genera two and $q(S)-2$.
		\end{itemize}
	\end{corollary}
	
	When $a$ is not birational onto its image, Mendes Lopes and Pardini
	\cite[Theorem~1.3(i)]{MLP} proved $K_S^2\ge4p_g(S)-9$ for $q(S)\ge5$ and
	$K_S$ ample. We obtain the following improvement.
	\begin{corollary}\label{cor:degree}
		Let $S$ be as in \autoref{thm:main}. If the Albanese map of $S$ is
		not birational onto its image, then $K_S^2\ge4p_g(S)-4$. If moreover
		$q(S)\ge4$ and $S$ admits no irrational pencil of genus at least two,
		then $K_S^2\ge4p_g(S)-3$.
	\end{corollary}
	\begin{proof}
		For the products in \autoref{thm:main}, $a$ is an embedding.
		For $C^{(2)}$, the Albanese map is, up to translation, the Abel map
		to $\Pic^2(C)$, which is birational onto its image \cite[Example~1]{HP}.
		Now apply \autoref{thm:main} and use the integrality of $K_S^2$.
	\end{proof}
	
	\medskip
	By studying wedge products of one-forms, Mendes Lopes and Pardini
	\cite[Theorem~1.1]{MLP} proved that if $q(S)\ge5$ and $K_S$ is ample, then
	\[
	K_S^2\ge4\chi(\cO_S)+\frac{10}{3}q(S)-8.
	\]
	For $q(S)\ge3$, if $S$ admits an irrational
	pencil of genus at least two, they deduced from the slope inequality of
	Xiao that $K_S^2\ge4p_g(S)-4$ except for the products in
	\autoref{thm:main}\,\textup{(i)} \cite[Proposition~2.3]{MLP}.
	In general, Lu and Zuo \cite[Theorem~1.3 and Corollary~1.4]{LZ} proved that
	\begin{equation}\label{eq:LZ}
		K_S^2\ge\min\left\{\frac92\chi(\cO_S),\,4p_g(S)-4\right\}.
	\end{equation}
	In particular, $K_S^2\ge4p_g(S)-4$ if $\chi(\cO_S)\ge8(q(S)-2)$ or
	$K_S^2\ge36(q(S)-2)$. For $q(S)\ge3$ and $K_S^2<\frac92\chi(\cO_S)$,
	Conti \cite[Theorems~1.1 and~1.2]{Conti} refined the description of the
	surfaces with $K_S^2=4p_g(S)-4$. For all other surfaces in this range,
	he proved the striking bound
	\[
	K_S^2\ge4p_g(S)-4+4(q(S)-2).
	\]
	
	We outline the proof of \autoref{thm:main}. Suppose $q(S)\ge3$ and $S$ has no irrational
	pencil of genus at least two. Let $T$ be a smooth minimal model of
	$a(S)$. Then $q(T)=q(S)$ and $p_g(T)\ge2q(T)-3$. For a related comparison
	when $q(S)\ge4$, see \cite[proof of Corollary~2.13]{Jiang23}.
	Put $\Delta_S=K_S^2-4\chi(\cO_S)$ and similarly for $T$. The identity
	\[
	K_S^2-(4p_g(S)-4)=\Delta_S-4(q(S)-2)
	\]
	suggests comparing $\Delta_S$ with $\Delta_T$. In \autoref{sec:comparison}
	we use a direct image sheaf on $T$ to show that $\Delta_T<\Delta_S$ whenever
	\[
	\deg a>1\qquad\text{and}\qquad
	\frac92\chi(\cO_S)\le K_S^2\le4p_g(S)-4.
	\]
	
	In \autoref{sec:main} we combine this comparison with the inequality of
	Du, Jiang, Ling and L\"u \cite[Theorem~1.2]{DJLL} to obtain $p_g(T)=2q(T)-3$
	in this range, assuming $K_S^2<4p_g(S)-4$ when $q(S)=3$.
	Mendes Lopes and Pardini \cite[Question~2]{MLP10}
	asked whether such surfaces without irrational pencils of genus at
	least two exist for $q(T)\ge4$. The answer is negative for $q(T)=5$ by
	Mendes Lopes, Pardini and Pirola \cite{MLPP12} and for $q(T)\ge6$ by
	Du and Ling \cite{DLa}. For $q(T)=3$, we apply \autoref{lem:chi} to
	the rational map $S\dashrightarrow T\simeq C^{(2)}$.

	\section{A comparison under rational maps}\label{sec:comparison}
	Given a dominant rational map $\varphi\colon S\dashrightarrow T$ of degree at least two,
	we seek a lower bound for $\Delta_S$ in terms of the invariants of $T$,
	where
	\[
	\Delta_S=K_S^2-4\chi(\cO_S),\qquad \Delta_T=K_T^2-4\chi(\cO_T).
	\]
	
	\begin{proposition}\label{prop:comparison}
		Let $\varphi\colon S\dashrightarrow T$ be a dominant rational map of
		degree $d\ge2$ between smooth minimal projective surfaces of general
		type. If $K_S^2\ge\frac92\chi(\cO_S)$, then
		\[
		\Delta_S>\min\{4\chi(\cO_T),\Delta_T\}.
		\]
	\end{proposition}
	
	Resolve $\varphi$ by a sequence of blow-ups $p\colon X\to S$ and put
	$f=\varphi\circ p\colon X\to T$. Let $R_p$ and $R_f$ be the ramification
	divisors of $p$ and $f$, respectively. Put $E=R_p, B=R_f-E, P=p^*K_S$ and $Q=f^*K_T$. Then  $K_X\sim P+E\sim Q+B+E, B\sim P-Q$, and $Q^2=dK_T^2$.
	\begin{lemma}\label{lem:ram}
		The divisor $B$ is effective. Moreover,
		\begin{equation}\label{eq:ram}
			0\le B\cdot Q\le K_S^2-Q^2,\qquad 0\le E\cdot Q\le(d-2)B\cdot Q.
		\end{equation}
	\end{lemma}
	\begin{proof}
		Write $B=B^+-B^-$, where $B^+$ and $B^-$ are effective and have no
		common components. Since $B+E$ is effective, $B^-$ is $p$-exceptional.
		If $B^-\neq 0$, then 
		\[
		0<-(B^-)^2\leq B\cdot B^-=-Q\cdot B^-\leq 0,
		\]
		a contradiction. Hence $B\geq 0$.

		Since both $P$ and $Q$ are nef, $K_S^2-Q^2=(P+Q)\cdot B\geq B\cdot Q\geq 0$.
		Let $E'$ be the sum, with multiplicities, of the components of $E$ meeting  $Q$ positively. Since $E'\cdot Q=E\cdot Q$, it suffices to show that $E'\leq (d-2)B$. Indeed, for any component $C$ of $E'$, we have 
		$B\cdot C=-Q\cdot C<0$. Thus $C$ is a component of $B$. Moreover, since $f(C)$ is a curve, the ramification index of $f$ along $C$
		is at most $d$. Hence $\mult_C E'\leq d-1-\mult_C B\leq d-2$.
		This proves the desired inequality.
	\end{proof}
	
	\begin{lemma}\label{lem:chi}
		The integer $(B-E)\cdot Q$ is even, and
		\begin{equation}\label{eq:chi}
			4\big(\chi(\cO_S)-d\chi(\cO_T)\big)
			\leq (B-E)\cdot Q+\frac{(B\cdot Q)^2+(E\cdot Q)^2}{Q^2}.
		\end{equation}
	\end{lemma}
	\begin{proof}
		Set $\cF=f_*\cO_X(B)$, a torsion-free sheaf of rank $d$.
		Since $P\sim Q+B$, $f_*\cO_X(P)\simeq\omega_T\otimes\cF$ by the projection formula.
		Only finitely many fibres of $f$ have positive dimension, so
		$R^1f_*\cO_X(P)$ has finite length and $R^if_*\cO_X(P)=0$ for $i\geq 2$.
		Since $P\cdot E=0$, by Riemann--Roch formula and Leray spectral sequence, we have
		\begin{equation}\label{eq:RR}
			\chi(\cO_S)=\chi(\cO_X(P))\le\chi(\omega_T\otimes\cF)
			=d\chi(\cO_T)+\tfrac12 c_1(\cF)\cdot K_T+\ch_2(\cF).
		\end{equation}
		Here $\ch_2$ denotes the degree of the second Chern character.
		
		\Step{Step 1. The slopes of $\cF$}
		For  an ample $\QQ$-divisor $H$ on $T$, let $\cG_1,\dots,\cG_\ell$ the successive quotients of the Harder--Narasimhan filtration of $\cF$ with respect to $H$. Put $r_i=\rk\cG_i$ and $\mu_i=c_1(\cG_i)\cdot H/r_{i}$. We claim that
		\begin{equation}\label{eq:HN}
			-E\cdot f^*H\le d\mu_i\le B\cdot f^*H,\qquad
			2c_1(\cF)\cdot H=(B-E)\cdot f^*H.
		\end{equation}
		
		Take a general member $C\in|nH|$ for  sufficiently large and divisible $n$. Since $f^*|nH|$ is base point free and  not composed with a pencil, both $C$ and $D=f^*C$ are smooth and irreducible by Bertini's theorem. We may assume that $f$ is finite flat over $C$ and all terms and quotients of the filtration are locally free along $C$.

		The restriction $u=f|_D\colon D\to C$ is finite flat of degree $d$. Since $\omega_{D/C}\simeq\cO_D(B+E)$,  we have
		$\cF|_C\simeq u_*\cO_D(B)$ and $(\cF|_C)^\vee\simeq u_*\cO_D(E)$ by base change and  duality.
		Now applying  Riemann--Roch formula on $C$ and $D$, we get 
		\begin{equation*}
			2nc_1(\cF)\cdot H=2\deg(\cF|_{C})=\chi(\cO_D(B))-\chi(\cO_D(E))=(B-E)\cdot D, 
		\end{equation*}
		which proves the equality in \eqref{eq:HN}.
		
		For any line bundle $L$ on $D$, we claim that $\mu_{\text{max}}(u_*L)\leq\frac{\deg L}{d}$. Indeed,  let $G$ be the maximal destabilizing subbundle of $u_*L$. Then $G$ is semistable, and so is $u^{\ast}G$ \cite[Lemma~3.2.2]{HL}. The inclusion $G\hookrightarrow u_{\ast}L$ induces a nonzero map $u^{\ast}G\to L$. Since its image is a quotient of $u^{\ast}G$ and a subsheaf of $L$, we obtain $d\mu_{\text{max}}(u_{\ast}L)=d\mu(G)=\mu(u^{\ast}G)\leq\deg L$.
		
		Restricting the filtration of $\cF$ to $C$ and dualizing the last quotient, we obtain $\cG_1|_{C}\hookrightarrow u_{\ast}\cO_{D}(B)$ and $(\cG_{\ell}|_{C})^{\vee}\hookrightarrow u_{\ast}\cO_{D}(E)$. Since $C\in |nH|$, these subbundles have slopes are $n\mu_1$ and $-n\mu_\ell$, respectively. Thus $dn\mu_1\leq B\cdot D=nB\cdot f^{\ast}H$ and $-dn\mu_\ell\leq E\cdot D=nE\cdot f^{\ast}H$. Since $\mu_1\geq \mu_i\geq \mu_\ell$ for each $i$, this proves the desired bounds in \eqref{eq:HN}.
		
		\Step{Step 2. The second Chern character of $\cF$}
		Since $\cG_i$ is torsion-free and slope semistable with respect to $H$, by the Bogomolov
		inequality \cite[Theorem~3.4.1]{HL} and the Hodge index theorem, we infer that
		\[
		2\ch_2(\cG_i)\le\frac{c_1(\cG_i)^2}{r_i}
		\le\frac{r_i\mu_i^2}{H^2}.
		\]
		By \eqref{eq:HN}, $(B\cdot f^*H-d\mu_i)(d\mu_i+E\cdot f^*H)\geq 0$.
		Expanding and  using $r_i\mu_i=c_1(\cG_i)\cdot H$, we obtain
		\begin{align*}
			2dH^2\ch_2(\cG_i)&\le d r_i\mu_i^2\\
			&\le \big((B-E)\cdot f^*H\big)\big(c_1(\cG_i)\cdot H\big)
			+\frac{r_i}{d}(B\cdot f^*H)(E\cdot f^*H).
		\end{align*}
		Since $\ch(\cF)=\sum_i\ch(\cG_i)$ and $\sum_ir_i=d$, we get
		\begin{align*}
			2dH^2\ch_2(\cF)&\le  \big((B-E)\cdot f^*H\big)\big(c_1(\cF)\cdot H\big)
			+(B\cdot f^*H)(E\cdot f^*H)\\
			&=\tfrac12\big((B\cdot f^*H)^2+(E\cdot f^*H)^2\big).
		\end{align*}
		By continuity in $H$, the above inequality and the equality in \eqref{eq:HN} holds for every nef divisor $H$. Taking  $H=K_T$, we infer that
		\[
		2c_1(\cF)\cdot K_T=(B-E)\cdot Q,\qquad
		4Q^2\ch_2(\cF)\le (B\cdot Q)^2+(E\cdot Q)^2.
		\]
		The equality shows that $(B-E)\cdot Q$ is even, and the desired inequality \eqref{eq:chi} follows from \eqref{eq:RR}.
	\end{proof}
	
	\begin{proof}[Proof of \autoref{prop:comparison}]
		By hypothesis,  $\Delta_S\geq K_S^2/9>0$.
		Since $\min\{4\chi(\cO_T),\Delta_T\}\leq \frac{1}{2}(4\chi(\cO_T)+\Delta_T)=\frac{1}{2}K_T^2$, it suffices to show that $\Delta_T<\Delta_S$ when $K_T^2\geq 2\Delta_S$. Under this assumption, by \autoref{lem:ram}, we have 
		\begin{equation}\label{eq:nine}
			0<2d\Delta_S\le Q^2\le K_S^2\le9\Delta_S.
		\end{equation}
		In particular, $d\le4$.
		
		\Step{Case I. $d=2$} In this case, $\Delta_S\geq 2\Delta_T$ holds even without \eqref{eq:nine}.
		
		The normalization of $T$ in $\CC(S)$ is a flat double cover of $T$,
		since a normal surface is Cohen--Macaulay and $T$ is smooth. Let
		$D_0$ be the branch divisor. At each step of the canonical resolution,
		let $m_i$ be the integral part of half the multiplicity of the current
		branch divisor at the center of the blow-up. By the double cover formulae
		\cite[(4.3) and (4.4)]{LZ} and the minimality of $S$, we have
		\begin{equation}\label{eq:double}
			\Delta_S\ge 2\Delta_T+K_T\cdot D_0+2\sum_i(m_i-1)\ge 2\Delta_T.
		\end{equation}
		Hence to $\Delta_T\leq\frac{1}{2}\Delta_S<\Delta_S$.
		
		\Step{Case II. $d=3$ or $4$}
		By \eqref{eq:nine}, $K_S^2\le\frac{3}{2} Q^2$. It follows from \eqref{eq:ram} that
		$0\leq B\cdot Q\leq K_S^2-Q^2\leq \frac{Q^2}{2}$ and $ 0\leq E\cdot Q\le 2B\cdot Q\le Q^2$.
		Substituting these bounds into \eqref{eq:chi}, we obtain
		\begin{align*}
			4\big(\chi(\cO_S)-d\chi(\cO_T)\big)&\leq (B-E)\cdot Q+\frac{(B\cdot Q)^2+(E\cdot Q)^2}{Q^2}\\
			&\leq \frac{3}{2}B\cdot Q\leq\frac{3}{2}(K_S^2-Q^2).
		\end{align*}
		Rewriting this inequality in terms of $\Delta_S$ and $\Delta_T$
		and using \eqref{eq:nine}, we get
		\[
		d\Delta_T-\Delta_S=4\big(\chi(\cO_S)-d\chi(\cO_T)\big)-\big(K_S^2-Q^2)\leq \frac{1}{2}\big(K_S^2-Q^2)
		\leq \frac{3}{2}\Delta_S.
		\]
		Hence $d\Delta_T\leq \frac{5}{2}\Delta_S<d\Delta_S$, as required.
	\end{proof}

	\section{The Noether inequality}\label{sec:main}
	In this section we prove the Noether inequality for surfaces with maximal Albanese dimension.
	The main task in proving \autoref{thm:main} is to show that the inequality
	$K_S^2\ge4p_g(S)-4$ can fail only for the products and symmetric squares
	described in the theorem.
	
	\begin{proof}[Proof of \autoref{thm:main}]
		The products in part~\textup{(i)} were treated in the introduction.
		For a smooth curve $C$ of genus three,
		$S=C^{(2)}$ is a minimal surface of general type with maximal Albanese
		dimension and $p_g(S)=q(S)=3$, $K_S^2=6$ \cite[Example~1]{HP}.
		
		If $q(S)=2$, the assertion follows from \eqref{eq:Severi}. Hence we
		may assume that $q(S)\ge3$ and that
		\begin{equation}\label{eq:range}
			\begin{cases}
				K_S^2<4p_g(S)-4,&\text{if }q(S)=3,\\
				K_S^2\le4p_g(S)-4,&\text{if }q(S)\ge4.
			\end{cases}
		\end{equation}
		By \cite[Proposition~2.3]{MLP}, we may assume that $S$ has no irrational pencil of genus at least two.
		
		\Step{Step 1. The Albanese image has Kodaira dimension 2}
		Let $T$ be a smooth minimal model of the Albanese image $a(S)$.
		Since $\Alb(S)$ is an abelian variety, the rational map $T\dashrightarrow\Alb(S)$ extends
		to a morphism. The factorization $S\dashrightarrow T\to\Alb(S)$ induces inclusions
		\[
		H^0(\Alb(S),\Omega_{\Alb(S)}^1)\hookrightarrow H^0(T,\Omega_T^1)
		\hookrightarrow H^0(S,\Omega_S^1).
		\]
		Their composite is an isomorphism, so $q(T)=q(S)$. Since $T\to\Alb(S)$
		is birational onto its image and factors through the Albanese map of
		$T$ up to translation, the latter is also birational onto its image.
		An irrational pencil of genus at least two on $T$ would induce one
		on $S$ by the Stein factorization. Hence $T$ also  has no irrational pencil of genus at least two.
		
		By the Castelnuovo--de Franchis theorem, the kernel of the wedge product map contains no nonzero decomposable element. Thus the wedge product
		induces a morphism
		\[
		\Gr(2,H^0(T,\Omega_T^1))\longrightarrow |K_T|.
		\]
		It is finite onto its image since the pullback of $\cO(1)$ is the Pl\"ucker bundle.
		Comparing dimensions, we get
		\begin{equation}\label{eq:wedge}
			p_g(T)\ge 2q(T)-3,\qquad \chi(\cO_T)\ge q(T)-2.
		\end{equation}
		In particular, $p_g(T)\ge3$, so $\kappa(T)\ge1$. If $\kappa(T)=1$,
		the elliptic fibration would have base genus at most one, whence
		$q(T)\le1+1=2$, a contradiction. Thus $T$ is of general type.
		
		\Step{Step 2. Reduction to $p_g(T)=2q(T)-3$}
		We claim that $K_S^2\ge\frac92\chi(\cO_S)$. Otherwise,
		\eqref{eq:LZ} and \eqref{eq:range} give $K_S^2=4p_g(S)-4$.
		By \cite[Theorem~1.3(2)]{LZ}, the canonical model of $S$ is a
		double cover of an elliptic surface over a curve of genus $q(S)-1$.
		Stein factorization of the induced map to this curve gives an
		irrational pencil of genus at least two on $S$, a contradiction.
		
		Let $d=\deg a=[\CC(S):\CC(T)]$. By \eqref{eq:range} and \eqref{eq:wedge}, we have
		\[
		\Delta_S\le4(q(S)-2)\le4\chi(\cO_T).
		\]

		If $d=1$, then we have  $S\simeq T$ by minimality and thus $\Delta_T=\Delta_S$;  while if $d>1$, then we have  $\Delta_T<\Delta_S$  by \autoref{prop:comparison}.
		Since the Albanese map of $T$ is birational onto its image, by
		\cite[Theorem~1.2]{DJLL}, we have
		\[
		K_T^2\ge6\chi(\cO_T)+2q(T)-6.
		\]
        Hence we get 
        \begin{equation}\label{eq:chain}
			2\chi(\cO_T)+2q(T)-6\le\Delta_T\le\Delta_S\le4(q(S)-2).
		\end{equation}
		
		For $q(S)=3$ the
		last one is strict by \eqref{eq:range}; while for $q(T)\ge4$ the first inequality is strict, since  equality would make $T$ a product of curves of genera
		two and $q(T)-2$ by \cite[Theorem~1.2(ii)]{DJLL}, contradicting the
		absence of irrational pencils of genus at least two. As $q(S)=q(T)$, we get
		$\chi(\cO_T)<q(T)-1$. In view of \eqref{eq:wedge}, we obtain
		\begin{equation}\label{eq:edge}
			\chi(\cO_T)=q(T)-2,\qquad p_g(T)=2q(T)-3,\qquad K_T^2\le8\chi(\cO_T).
		\end{equation}
		
		\Step{Step 3. The case $q(T)\ge4$}
		If $q(T)\ge6$, \eqref{eq:edge} and \cite[Theorem~1.1]{DLa} imply
		that $T$ admits an irrational pencil of genus at least two, a contradiction.
		If $q(T)=5$, then $p_g(T)=7$, contrary to
		\cite[Theorem~1.1]{MLPP12}. Hence $q(T)=4$ and $p_g(T)=5$.
		By Barja, Naranjo and Pirola \cite[Theorem~1.3]{BNP},
		$K_T^2\ge16$. Thus
		\[
		8\le\Delta_T\le\Delta_S\le8.
		\]
		Hence $d=1$, $S\simeq T$ and $K_S^2=16$, with $p_g(S)=5$ and $a$ birational onto its image.
		
		\Step{Step 4. The case $q(T)=3$}
		We have $p_g(T)=q(T)=3$.
		The classification of surfaces with these invariants, begun by Catanese,
		Ciliberto and Mendes Lopes \cite{CCM} and completed independently by
		Hacon and Pardini \cite[Theorem~2.2]{HP} and by Pirola \cite{Pirola},
		gives $T\simeq C^{(2)}$ for a smooth curve $C$ of genus three. Indeed,
		the other case has $K_T^2=8$ and hence $\Delta_T=4$, contrary to
		$\Delta_T\le\Delta_S<4$. Thus $K_T^2=6$, $\chi(\cO_T)=1$ and $\Delta_T=2$.
		
		It remains to show that $d=1$. Suppose to the contrary that $d>1$.
		Then $2=\Delta_T<\Delta_S<4$, whence $\Delta_S=3$ and
		$K_S^2\le9\Delta_S=27$. If $d=2$, we have $\Delta_S\ge2\Delta_T=4$ by \eqref{eq:double}, a contradiction. Thus  we get  $d\ge3$.
		The Abel map contracts every rational curve on $T$. Its only possible
		positive-dimensional fiber is the $(-2)$-curve corresponding to the
		hyperelliptic pencil \cite[Example~1]{HP}. Since every component of $E$
		is rational, each maps to a point or to this $(-2)$-curve. Thus $E\cdot Q=f_*E\cdot K_T=0$ by adjunction.
		
		By \autoref{lem:chi}, $B\cdot Q$ is even, whereas $K_S^2=4\chi(\cO_S)+3$
		is odd. Since $Q^2=6d$, it follows from \eqref{eq:ram} that
		\begin{equation}\label{eqn:bq-bound}
		0\le B\cdot Q\le K_S^2-6d-1\le8.
		\end{equation}
		Since $4\chi(\cO_S)=K_S^2-3$, combining \eqref{eqn:bq-bound} and \eqref{eq:chi}, we get 
		\[
		2d-2\le 4[\chi(\cO_S)-d]-B\cdot Q\le\frac{(B\cdot Q)^2}{6d},
		\]
		 and thus 
		\[
		72\le12d(d-1)\le(B\cdot Q)^2\le64,
		\]
        a contradiction. 
	\end{proof}\qedhere

	\section{The minimum of \texorpdfstring{$K_S^2$}{K\_S\texttwosuperior}}\label{sec:pairs}
	To answer Debarre's question, we determine the minimum of $K_S^2$ for
	fixed $p_g(S)$ and $q(S)$ and identify the Albanese dimensions in which
	this minimum is attained.
	
	\begin{proof}[Proof of \autoref{cor:pairs}]
		Since $\chi(\cO_S)>0$, we have $p_g(S)\ge q(S)$. For $q(S)=0$,
		use the Noether inequality, $K_S^2>0$ and the examples in
		\cite[\S\,VII.8-10]{BHPV}.
		
		\Step{Albanese dimension two}
		By Beauville's inequality $p_g(S)\geq 2q(S)-4$ and \autoref{thm:main}, we have the desired  inequality. Products and symmetric squares realize the two exceptional minima.
		For a pair in the last row put $b=q(S)-1$ and $n=p_g(S)-2b+1$. Then $b\ge1$ and
		$n\ge0$, with $b\ge3$ if $n=0$.
		
		We use double covers of $Y=C\times E$, where $C$ is of genus $b$ and
		$E$ is elliptic (cf.~\cite[Example~3]{Xiao}, \cite[Example~7.1]{Manetti},
		\cite[Example~3.1]{Conti}). For $n>0$ take $M=\cO_C(nw)$ with $|2w|$
		base point free, and choose $C$ to be hyperelliptic and $w$ to be a Weierstrass point
		if $b\ge2$;
		for $n=0$ take $M$ of order two
		(cf.~\cite[Theorem~3.0.5(iii)]{MLPgeo}). Put $L=M\boxtimes\cO_E(e)$
		for $e\in E$. Then $|2L|$ is base point free and $K_Y+L$ is ample.
		Take the double cover $S\to Y$ branched along a general member of $|2L|$.
		The branch divisor is smooth and, for $n=0$, consists of two disjoint
		fibers of $Y\to E$. Thus $S$ is smooth and connected with ample $K_S$.
		The Albanese map of $S$ is nothing just the composition of the double cover with the Albanese map of $C\times E$.
		In particular, $S$ is of maximal Albanese dimension.
		Since $H^0(C,M^{-1})=0$,  $H^1(Y,L^{-1})=0$ by K\"unneth formula. Hence
		\[
		q(S)=b+1,\qquad p_g(S)=2b-1+n,\qquad
		K_S^2=4(2b-2+n)=4p_g(S)-4.
		\]
		
		\Step{Albanese dimension one}
		Let $f\colon S\to B$ be the Albanese fibration of $S$.
		Then the genus of the base is $b=q(S)$.
		Denote by $g\ge2$ the genus of a general fiber.
		By the  semipositivity and Xiao's slope inequality
		\cite[Theorem~2]{Xiao},
		\[
		\chi(\cO_S)-(g-1)(b-1)=\deg f_*\omega_{S/B}\ge0,\qquad
		K_{S/B}^2\ge2\deg f_*\omega_{S/B}.
		\]
		When the degree is zero, the second inequality follows from the nefness of
		$K_{S/B}$. Hence
		\[
		p_g(S)\ge2b-2,\qquad
		K_S^2\ge2\chi(\cO_S)+6(g-1)(b-1)\ge2p_g(S)+4(b-1).
		\]
		
		We construct examples for every $b\ge1$, including the known case $b=1$
		\cite[\S2.5(b)]{MLPgeo}. Let $d=p_g(S)-2b+2$.
		Then $d\ge0$ and $d+b\ge2$.
		Let $B'$ be the smooth projective model of the curve
		\[
		y^2=\prod_{j=1}^{2b}(x^2-j).
		\]
		It has genus $2b-1$. The involution $\tau(x,y)=(-x,-y)$ exchanges the two points over
		$0$ and the two over $\infty$, so it acts freely. The quotient map
		$\eta\colon B'\to B$ is \'etale and $g(B)=b$. Let
		\[
		p=(1,0)\in B',\qquad L=\cO_{B'}((d+1)p-\tau(p)),\qquad \mathcal E=\eta_*L.
		\]
		Let $\pi: B' \to \mathbb{P}^1$ be the projection defined by $(x,y) \mapsto x$.
		Then $\cO_{B'}(2p) \simeq \cO_{B'}(2\tau(p)) \simeq \pi^*\mathcal{O}_{\mathbb{P}^1}(1)$.
		Hence
		\[
		L^2\simeq(\tau^*L)^2\simeq \pi^*\cO_{\mathbb P^1}(d).
		\]
		By \'etale base change,
		\[
		\eta^*\mathcal E=L\oplus\tau^*L.
		\]
		Hence $\deg\mathcal E=d$ and $H^0(B,\mathcal E^\vee)=0$. Indeed, $\deg L=d$,
		and even when $d=0$ the bundle $L$ is nontrivial since $p\not\sim\tau(p)$.
		
		Let $\rho\colon Y=\mathbb P_B(\mathcal E)\to B$ be the projective bundle,
		and $H$ the tautological divisor.
		To find a smooth member of $|6H-2\rho^*\det\mathcal E|$, we use the isomorphism
		\[
		\rho_*\cO_Y(6H-2\rho^*\det\mathcal E)
		\simeq\operatorname{Sym}^6\mathcal E\otimes(\det\mathcal E)^{-2}.
		\]
		By pulling back to $B'$, one gets
		\begin{equation}\label{eqn-iso}
			\begin{aligned}
				\eta^*\bigl(\operatorname{Sym}^6\mathcal E
				\otimes(\det\mathcal E)^{-2}\bigr)
				&\,\simeq \operatorname{Sym}^6(L\oplus\tau^*L)
				\otimes(L\otimes\tau^*L)^{-2}\\
				&\,\simeq \bigoplus_{i=0}^{6}
				L^{4-i}\otimes(\tau^*L)^{i-2}.
			\end{aligned}
		\end{equation}
		The first summand is
		\[
		L^4\otimes(\tau^*L)^{-2}\simeq \pi^*\cO_{\mathbb P^1}(d).
		\]
		
		Choose $d$ general points $a_1,\ldots,a_d\in\mathbb P^1$
		such that the $2d$ points $\pm a_i$ are distinct and
		avoid the branch locus of $\pi$.
		Take a section $\alpha$ of $\pi^*\cO_{\mathbb P^1}(d)$
		with zero divisor $\sum_{i=1}^d\pi^{-1}(a_i)$
		(a nonzero constant if $d=0$), and put
		$\beta=\tau^*\alpha$.
		Since $\pi\circ\tau=-\pi$, we have
		\[
		\operatorname{div}(\beta)
		=\sum_{i=1}^d\pi^{-1}(-a_i).
		\]
		In particular, the zero divisors of $\alpha$ and $\beta$
		are reduced and have disjoint supports.
		
		Note that $\alpha,\beta$ can be viewed as sections of the first and last summand in \eqref{eqn-iso}.
		The sum of the two corresponding sections is
		a $\tau$-invariant section of $\eta^*\bigl(\operatorname{Sym}^6\mathcal E
		\otimes(\det\mathcal E)^{-2}\bigr)$ and hence descends to $Y$.
		Over $B'$, the resulting divisor has local equation
		\[
		\alpha U^6+\beta V^6=0.
		\]
		It meets each fiber over $\{\alpha\beta\ne0\}$ in six
		distinct points. At a zero of $\alpha$, choose a local
		parameter $t$ on $B'$ and put $z=V/U$. The local equation
		at the unique intersection point with the fiber is
		\[
		F(t,z)=\alpha(t)+\beta(t)z^6=0.
		\]
		Since $\alpha$ has a simple zero, we have
		\[
		\frac{\partial F}{\partial t}(0,0)=\alpha'(0)\ne0.
		\]
		The same argument applies to the zeros of $\beta$.
		Thus the divisor is smooth over the \'etale cover $B'$
		and hence is smooth on $Y$.
		
		Let $\Pi\colon S\to Y$ be the double cover defined by this divisor linearly equivalent to $\cO_{Y}(3H-\rho^*\det\mathcal E)^{\otimes2}$.
		Then $S$ is smooth.
		According to the canonical bundle formula, one has
		\[
		K_Y\sim-2H+\rho^*(K_B+\det\mathcal E),\qquad
		K_S\sim\Pi^*(H+\rho^*K_B).
		\]
		The divisor $K_S$ is ample
		since both summands of $\eta^*(\mathcal E\otimes\omega_B)$ have
		degree $d+4b-4>0$. By Serre's duality, one has
		\[
		q(S)-b=h^1(Y,H+\rho^*K_B)=h^0(B,\mathcal E^\vee)=0,
		\]
		so all one-forms come from $B$. By the Riemann--Roch formula and $H^2=d$, we infer that
		\[
		p_g(S)=h^0(B,\mathcal E\otimes\omega_B)=2b-2+d,\qquad
		K_S^2=8(b-1)+2d.
		\]
		The last assertion follows from
		\[
		(4p_g(S)-4)-\bigl(2p_g(S)+4(q(S)-1)\bigr)=2\bigl(p_g(S)-2q(S)\bigr).\qedhere
		\]
	\end{proof}
    
\vspace{1ex}
{\noindent \bf Declaration of AI use}
The authors had been working on the problem addressed in this paper for a long time and had already developed the main ideas of the proof. Shortly after establishing Reid’s conjecture for surfaces whose Albanese map is birational onto its image in [DJLL], they completed the present paper. 

AI tools were used solely to improve the English exposition and to assist in checking calculations in the proofs. The authors independently verified all mathematical arguments and take full responsibility for the final manuscript.
	\raggedbottom
	

\begin{thebibliography}{99}
		\raggedright
		\setlength{\itemsep}{2pt}
		\small
		
		\bibitem{BNP} M.~A.~Barja, J.~C.~Naranjo and G.~P.~Pirola,
		\emph{On the topological index of irregular surfaces},
		J. Algebraic Geom. \textbf{16} (2007), 435--458.
		
		\bibitem{BPS} M.~A.~Barja, R.~Pardini and L.~Stoppino,
		\emph{Surfaces on the Severi line}, J. Math. Pures Appl. (9) \textbf{105} (2016), 734--743.
		
		\bibitem{BHPV} W.P. Barth, K. Hulek, C.A.M. Peters, A. Van de Ven, 
		\emph{Compact Complex Surfaces}, 2nd edition, Ergebnisse der Mathematik und ihrer Grenzgebiete, 3. Folge, A Series of Modern Surveys in Mathematics (Results in Mathematics and Related Areas, 3rd Series, A Series of Modern Surveys in Mathematics), vol.4, Springer-Verlag, Berlin, 2004.
		
		\bibitem{Bombieri} E.~Bombieri, \emph{Canonical models of surfaces of general type},
		Publ. Math. Inst. Hautes \'Etudes Sci. \textbf{42} (1973), 171--219.
		
		\bibitem{CCM} F.~Catanese, C.~Ciliberto and M.~Mendes Lopes,
		\emph{On the classification of irregular surfaces of general type with nonbirational
			bicanonical map}, Trans. Amer. Math. Soc. \textbf{350} (1998), 275--308.
		
		
		
		
		
		
		
		
		
		\bibitem{CMLP} C.~Ciliberto, M.~Mendes Lopes and R.~Pardini,
		\emph{The classification of minimal irregular surfaces of general type with $K^2=2p_g$},
		Algebr. Geom. \textbf{1} (2014), 479--488.
		
		\bibitem{CMLR} C.~Ciliberto, M.~Mendes Lopes and X.~Roulleau,
		\emph{On Schoen surfaces}, Comment. Math. Helv. \textbf{90} (2015), 59--74.
		
		\bibitem{Conti} F.~Conti, \emph{Surfaces close to the Severi lines},
		Math. Nachr. \textbf{295} (2022), 71--88.
		
		\bibitem{Debarre} O.~Debarre, \emph{In\'egalit\'es num\'eriques pour les surfaces de type
			g\'en\'eral}, with an appendix by A.~Beauville,
		Bull. Soc. Math. France \textbf{110} (1982), 319--346.
		
		\bibitem{DebarreAdd} O.~Debarre, \emph{Addendum \`a \lq\lq In\'egalit\'es num\'eriques pour les
			surfaces de type g\'en\'eral\rq\rq}, Bull. Soc. Math. France \textbf{111} (1983), 301--302.
		
		\bibitem{DJLL} J.~Du, Z.~Jiang, S.~Ling and X.~L\"u,
		\emph{A Severi type inequality for surfaces with birational Albanese morphism},
        \href{https://doi.org/10.48550/arXiv.2612.21410}{arXiv: 2612.21410}.
		
		\bibitem{DLa} J.~Du and S.~Ling, \emph{Algebraic surfaces of general type with $p_g=2q-3$},
		\href{https://arxiv.org/abs/2612.04806v1}{arXiv:2612.04806v1}.
		
		\bibitem{HP} C.~D.~Hacon and R.~Pardini, \emph{Surfaces with $p_g=q=3$},
		Trans. Amer. Math. Soc. \textbf{354} (2002), 2631--2638.
		
		
		\bibitem{Horikawa} E.~Horikawa, \emph{Algebraic surfaces of general type with small $c_1^2$. I},
		Ann. of Math. (2) \textbf{104} (1976), 357--387.
		
		
		\bibitem{HL} D.~Huybrechts and M.~Lehn, \emph{The Geometry of Moduli Spaces of Sheaves},
		second edition, Cambridge University Press, Cambridge, 2010.
		
		
		\bibitem{Jiang23} Z.~Jiang, \emph{Angehrn--Siu--Helmke's method applied to abelian varieties},
		Forum Math. Sigma \textbf{11} (2023), e38.
		
		
		\bibitem{Konno} K.~Konno, \emph{Even canonical surfaces with small $K^2$, III},
		Nagoya Math. J. \textbf{143} (1996), 1--11.
		
		\bibitem{LZ} X.~Lu and K.~Zuo, \emph{On Severi type inequalities for irregular surfaces},
		Int. Math. Res. Not. IMRN \textbf{2019} (2019), 231--248.
		
		\bibitem{Manetti} M.~Manetti, \emph{Surfaces of Albanese general type and the Severi conjecture},
		Math. Nachr. \textbf{261--262} (2003), 105--122.
		
		\bibitem{MLP10} M.~Mendes Lopes and R.~Pardini, \emph{On surfaces with $p_g=2q-3$},
		Adv. Geom. \textbf{10} (2010), 549--555.
		
		\bibitem{MLP} M.~Mendes Lopes and R.~Pardini,
		\emph{Severi type inequalities for irregular surfaces with ample canonical class},
		Comment. Math. Helv. \textbf{86} (2011), 401--414.
		
		\bibitem{MLPgeo} M.~Mendes Lopes and R.~Pardini, \emph{The geography of irregular surfaces},
		in \emph{Current Developments in Algebraic Geometry}, Math. Sci. Res. Inst. Publ.
		\textbf{59}, Cambridge Univ. Press, Cambridge, 2012, 349--378.
		
		\bibitem{MLPP12} M.~Mendes Lopes, R.~Pardini and G.~P.~Pirola,
		\emph{On surfaces of general type with $q=5$},
		Ann. Sc. Norm. Super. Pisa Cl. Sci. (5) \textbf{11} (2012), 999--1007.
		
		\bibitem{Noether} M.~Noether, \emph{Zur Theorie des eindeutigen Entsprechens
			algebraischer Gebilde. Zweiter Aufsatz}, Math. Ann. \textbf{8} (1875), 495--533.
		
		\bibitem{Pardini} R.~Pardini, \emph{The Severi inequality $K^2\ge4\chi$ for surfaces of maximal
			Albanese dimension}, Invent. Math. \textbf{159} (2005), 669--672.
		
		\bibitem{Pirola} G.~P.~Pirola, \emph{Surfaces with $p_g=q=3$},
		Manuscripta Math. \textbf{108} (2002), 163--170.
		
		\bibitem{Schoen} C.~Schoen, \emph{A family of surfaces constructed from genus $2$ curves},
		Internat. J. Math. \textbf{18} (2007), 585--612.
		
		\bibitem{Xiao} G.~Xiao, \emph{Fibered algebraic surfaces with low slope},
		Math. Ann. \textbf{276} (1987), 449--466.
		
	\end{thebibliography}
\end{document}